\documentclass[11pt]{amsart}

\usepackage{amsmath, amsfonts, amssymb,amsthm}
\usepackage{amstext}
\usepackage{mathrsfs}
\usepackage{float,epsf,subfigure}
\usepackage[all,cmtip]{xy}
\usepackage{hyperref}
\usepackage{algorithm}
\usepackage{algorithmic}
\usepackage{mathtools}
\usepackage{float}
\usepackage{bm}

\makeatletter
\@namedef{subjclassname@2020}{\textup{2020} Mathematics Subject Classification}
\makeatother

\newtheorem{theorem}{Theorem}[section]

\newtheorem{pro}[theorem]{Proposition}

\newtheorem{cor}[theorem]{Corollary}
\newtheorem{def-thm}[theorem]{Definition-Theorem}
\newtheorem{lemma}[theorem]{Lemma}

\newtheorem{example}[theorem]{Example}

\theoremstyle{plain}
\theoremstyle{definition}

\def\min{\mathop{\mathrm{min}}}

\newcommand{\C}{\mathbb{C}}

\newcommand{\dd}{\mathrm{d}}
\newcommand{\ii}{\mathrm{i}}

\numberwithin{equation}{section}

\begin{document}

\title[]{A Schwarzian Analogue of the Briot-Bouquet Theorem}
\author[ ] {D.H. Zhao, J. Zhang and L.W. Liao}

\address{School of Mathematics \\ Nanjing University \\ Nanjing, P. R. China}
\email{donghaizhao2021@163.com}
\address{School of Mathematics \\ China University of Mining and Technology \\ Xuzhou 221116, P. R. China}
\email{zhangjie1981@cumt.edu.cn}
\address{School of Mathematics \\ Nanjing University \\ Nanjing, P. R. China}
\email{maliao@nju.edu.cn}

\subjclass[2020]{30D35, 30D20, 34M05}
\keywords{Schwarzian derivative; Briot-Bouquet differential equation; meromorphic function; Nevanlinna theory.}
\thanks{This research is supported by the National Natural Science Foundation of China (Grant No. 12171232, 12471077).}
\date{}

\begin{abstract}
Let $f$ be a nonconstant meromorphic function in $\C$ and $S_f$ denote its Schwarzian derivative. Motivated by the study of Briot-Bouquet differential equations, we prove that $f$ and $S_f$ are algebraically dependent over $\C$ if and only if $f\in W$. This gives a Schwarzian analogue of the classical Briot-Bouquet theorem.
\end{abstract}

\maketitle
\thispagestyle{empty}

\section{Introduction}\label{sec:intro}

Two meromorphic functions $f$ and $g$ are called algebraically dependent over $\mathbb{C}$ if there exists a nonzero polynomial $P\in\mathbb{C}[X,Y]$ satisfying the equation $P(f,g)=0$.

\par Let $f$ be a nonconstant meromorphic function in $\C$. In \cite{B-B1,B-B2} Briot and Bouquet proved that $f$ and $f'$ are algebraically dependent over $\mathbb{C}$ if and only if $f\in W$, where $W$ consists of rational functions, elliptic functions and rational functions of $e^{az}$ for some nonzero complex constant $a$.
\par Hille \cite{Hille} introduced the higher-order Briot-Bouquet differential equation
\begin{equation}\label{0.1}
P(f,f^{(k)})=0,
\end{equation}
where $k\geq2$. For $k=2$, Picard \cite{Picard} proved that every meromorphic solution belongs to $W$. Nearly a century later, Bank and Kaufman \cite{BK} gave another proof of this result. It is easy to see that for every function $f\in W$ and every natural integer $k$ there exists an equation of the form \eqref{0.1} which $f$ satisfies. These results yield the following characterization of $W$.

\begin{pro}\label{prop:BB}
Let $f$ be a nonconstant meromorphic function in $\C$. Then the following statements are equivalent.
\begin{enumerate}
\item[\textup{(i)}] $f\in W$.

\item[\textup{(ii)}] $P(f,f')=0$ for some nonzero polynomial $P\in\C[X,Y]$.

\item[\textup{(iii)}] $P(f,f'')=0$ for some nonzero polynomial $P\in\C[X,Y]$.
\end{enumerate}
\end{pro}

\par For odd $k$, Eremenko \cite{Ere82} proved that every meromorphic solution with at least one pole belongs to $W$.
Eremenko, Liao and Ng \cite{ELN} extended this result to all $k\geq2$. Yanchenko \cite{Yanchenko} proved that all entire solutions of \eqref{0.1} belong to $W$ under additional assumptions on $P$.
\par Recently, Marques \cite{Marques} and Eremenko, Ng and Zhang \cite{ENZ} independently proved
that every entire solution $f$ of \eqref{0.1} either belongs to $W$ or satisfies a linear differential equation
$$f^{(k)}+af+b=0,$$
where $a$ and $b$ are constants.
\par The following example shows that the linear case cannot be omitted for any $k\geq3$.
\begin{example}{\rm\cite{ENZ}}\label{ex:higher}
Let $k\geq3$ be an integer and
$$f(z)=e^z+e^{\omega z},\qquad \omega=e^{2\pi\ii/k}.$$
Then $f^{(k)}-f=0$. Since $\omega\notin\mathbb{R}$,
$f$ has no nonzero period. Hence $f\notin W$.
\end{example}
\par By Proposition \ref{prop:BB}, for $k=1$ or $2$, $f\in W$ if and only if $f$ and $f^{(k)}$ are algebraically dependent over $\C$. However, Example \ref{ex:higher} shows that for $k\geq3$, the algebraic dependence of $f$ and $f^{(k)}$ does not imply that $f\in W$.
\par We now consider the Schwarzian derivative of a nonconstant
meromorphic function $f$, defined by
$$S_f=\frac{f'''}{f'}-\frac{3}{2}\left(\frac{f''}{f'}\right)^2.$$
The autonomous Schwarzian differential equations are of the form
\begin{equation}\label{0.2}
(S_f)^m=R(f),
\end{equation}
where $m$ is a positive integer and $R$ is a rational function.
\par Ishizaki \cite{Ishizaki-1991} established a classification with six canonical forms for \eqref{0.2}. Recently, Liao and Wu \cite{LW}, Zhang, Liao, Wu and Zhao \cite{ZLLWZ} and Zhao, Zhang and Liao \cite{Zhao} obtained a complete classification of the transcendental meromorphic solutions of \eqref{0.2}.
\par It follows from \cite{LW,ZLLWZ,Zhao} that every nonconstant meromorphic solution of \eqref{0.2} belongs to $W$. It is therefore natural to ask whether $f\in W$ if and only if $f$ and $S_f$ are algebraically dependent over $\C$.
\par To answer this question, we consider the general algebraic Schwarzian differential equation
\begin{equation}\label{1.1}
P(f,S_f)=P_n(f){S_f}^n+P_{n-1}(f){S_f}^{n-1}+\dots+P_0(f)=0,
\end{equation}
where $n$ is a positive integer, $P_0,\ldots,P_n$ are polynomials in $f$ with constant coefficients and $P_n\not\equiv0$.
\par Hotzel and Jank \cite{HJ} studied algebraic Schwarzian differential equations with variable coefficients. For constant coefficients, it follows from \cite[Corollary~2.2]{HJ} that if $P$ is irreducible and \eqref{1.1} admits a transcendental meromorphic solution, then
$$\deg_f P\leq 4\deg_{S_f}P.$$
\par Clearly, if $P_j\equiv0$ for $1\leq j<n$, then \eqref{1.1} reduces to an equation of the form \eqref{0.2}. However, the following Example \ref{ex:nonpower} shows that a transcendental entire function can satisfy \eqref{1.1} without satisfying \eqref{0.2}.
\begin{example}\label{ex:nonpower}
Let $f(z)=e^{2z}+e^z$. Then $f$ satisfies
$$\big[(4f+1)(2S_f+1)+12f+6\big]^2=36(4f+1).$$
However, it follows from \cite{LW,ZLLWZ,Zhao} that $f$ does not satisfy any equation of the form \eqref{0.2}.
\end{example}
\par In this paper, we study \eqref{1.1} and obtain the following result by analyzing the poles of $S_f$ and applying Nevanlinna theory.
\begin{theorem}\label{thm:main}
Let $f$ be a nonconstant meromorphic function in $\C$.
Then $f$ satisfies \eqref{1.1} for some nonzero polynomial
$P\in\C[X,Y]$ if and only if $f\in W$.
\end{theorem}
\par Combining Proposition \ref{prop:BB} with Theorem \ref{thm:main}, we obtain the following corollary.
\begin{cor}\label{cor:equiv}
Let $f$ be a nonconstant meromorphic function in $\mathbb{C}$. Then the following statements are equivalent.
\begin{enumerate}
\item[\textup{(i)}] $f\in W$.

\item[\textup{(ii)}] $P(f,f')=0$ for some nonzero polynomial $P\in\C[X,Y]$.

\item[\textup{(iii)}] $P(f,f'')=0$ for some nonzero polynomial $P\in\C[X,Y]$.

\item[\textup{(iv)}] $P(f,S_f)=0$ for some nonzero polynomial $P\in\C[X,Y]$.
\end{enumerate}
\end{cor}

\section{Lemmas}\label{sec:lemmas}
\begin{lemma}\label{Laine1.1.1}{\rm\cite{Laine}}
Let $g:(0,+\infty)\to\mathbb{R}$, $h:(0,+\infty)\to\mathbb{R}$ be monotone increasing functions such that $g(r)\leq h(r)$ outside of an exceptional set $E$ of finite linear measure. Then, for any $\alpha>1$, there exists $r_0>0$ such that $g(r)\leq h(\alpha r)$ for all $r>r_0$.
\end{lemma}

\begin{lemma}\label{L.Laine}{\rm\cite{Laine}}
Let $f$ be a transcendental meromorphic function and $k\geq 1$ be an integer. Then
$$m\bigg{(}r,\frac{f^{(k)}}{f}\bigg{)}=O\big(\log T(r,f)+\log r\big)$$ possibly outside a set E of r with finite linear measure,
and if $f$ is of finite order of growth, then
$$m\bigg{(}r,\frac{f^{(k)}}{f}\bigg{)}=O(\log r).$$
\end{lemma}

\begin{lemma}\label{Ishizaki}\rm{\cite{Ishizaki-1991}}
Let $w(z)$ be a meromorphic function.
\begin{itemize}
  \item [(a)] If $z_0$ is a simple pole of $w(z)$, then $S(w,z)$ is analytic at $z_0$.

  \item [(b)]If $z_0$ is a multiple pole of $w(z)$ or a zero of $w'(z)$, then $z_0$ is a double
pole of $S(w,z)$. Further, if $$w(z)=c_m{(z-z_0)}^{-m}+c_{m+1}{(z-z_0)}^{-m+1}+\cdots$$
or $$w(z)=c_0+c_m{(z-z_0)}^{m}+c_{m+1}{(z-z_0)}^{m+1}+\cdots$$
with $c_m\neq0$, $m\geq2$, in a neighborhood of $z_0$, then we have
$$S(w,z)=[(1-m^2)/2]{(z - z_0)}^{-2} + [(m^2-1)c_{m+1}/mc_m]{(z-z_0)}^{-1}+\cdots$$
or
$$S(w,z)=[(1-m^2)/2]{(z - z_0)}^{-2} + [(1-m^2)c_{m+1}/mc_m]{(z-z_0)}^{-1}+\cdots,$$
respectively.

  \item [(c)] $S(\gamma \circ w,z)=S(w,z)$ for any M\"{o}bius transformation $\gamma$.
\end{itemize}

\end{lemma}

\begin{lemma}\cite[Theorem~5.2]{CP}\label{CP1}
The meromorphic functions $f$, $g$ on $\mathbb{C}^n$ are algebraically dependent if and only if one of the following holds:
\begin{enumerate}
\item[\textup{(i)}] There exists a meromorphic function $h$ on $\mathbb{C}^n$ and rational functions $R_1$, $R_2$ on $\mathbb{C}$, so that $f=R_1\circ h$, $g=R_2\circ h$.
\item[\textup{(ii)}] There exists an entire function $h$ on $\mathbb{C}^n$ and elliptic functions $\varphi_1$, $\varphi_2$ with the same periods, so that $f=\varphi_1\circ h$, $g=\varphi_2\circ h$.
\end{enumerate}
\end{lemma}

\begin{lemma}\label{ZZ2023}{\rm\cite[Lemma~2.3]{ZZ}}
Let $f$ be an entire function of period $2\pi\ii$.
If $T(r,f)=O(r)$, then
\[
f(z)=R(e^z),
\]
where $R$ is a rational function.
\end{lemma}

\section{Proof of Theorem~\ref{thm:main}}\label{sec:proof}

\begin{proof}
We first prove sufficiency. Suppose that $f\in W$. If $S_f$ is a constant \(c\), we can take \(P(X,Y)=Y-c\). Now we consider that $S_f$ is nonconstant. By applying Lemma \ref{CP1} to $f$ and $S_f$ as $n=1$, we could obtain \eqref{1.1} for some nonzero \(P\) in each case.
\par Next we prove the necessity. Suppose $f$ satisfies \eqref{1.1}. From \cite{ZLLWZ} and \cite{Zhao} we obtain that $f\in W$, if $f$ is rational or $S_f$ is constant.
\par Now we can assume that $f$ is transcendental and $S_f$ is nonconstant. Let $d_1=\deg_f P$. If $d_1=0$, then $P(f,S_f)$ reduces to a polynomial $P(S_f)$ and \eqref{1.1} yields $S_f$ is constant, a contradiction.
\par Thus $d_1\geq1$. If $S_f$ has only finitely many poles, then $N(r,S_f)=O(\log r)$. From \eqref{1.1}, we have
\begin{equation}\label{3.1}
f^{d_1}=\frac{P_1(f,S_f)}{Q_1(S_f)},
\end{equation}
where $P_1$ is a polynomial in $f$, $S_f$ such that $\deg_f P_1<d_1$ and $Q_1(S_f)\not\equiv 0$ is a polynomial in $S_f$. Then it follows from \eqref{3.1} that
\begin{equation}\label{3.2}
d_1 T(r,f)\leq (d_1-1)T(r,f)+O(T(r,S_f)).
\end{equation}
By applying Lemma \ref{L.Laine} to $S_f$, we have
$$m(r,S_f)=O\big(\log T(r,f)+\log r\big)$$
 possibly outside a set $E$ of $r$ with finite linear measure. Then by combining $N(r,S_f)=O(\log r)$, \eqref{3.2} gives
\begin{equation}\label{3.3}
T(r,f)\leq O\big(\log T(r,f)+N(r,S_f)+\log r\big)\leq O\big(\log T(r,f)+\log r\big),
\end{equation}
as $r\not\in E$, a contradiction. Hence $S_f$ has infinitely many poles.

\par Let $\{z_j\}_{j=1}^{\infty}$ be a sequence of distinct poles of $S_f$. By Lemma \ref{Ishizaki}, for each pole $z_j$ of $S_f$, we can express $f$ and $S_f$ as Laurent series expansions around $z_j$:
$$f(z)=c_{m_j}{(z-z_j)}^{-m_j}+O{(z-z_j)}^{-m_j+1}$$
or
 $$f(z)=c_0+c_{m_j}{(z-z_j)}^{m_j}+O{(z-z_j)}^{m_j+1},$$
 with $c_{m_j}\neq0$, $m_j\geq2$, and
$$S_f(z)=\frac{1-m_j^2}{2}(z-z_j)^{-2}+O\left({z-z_j}\right)^{-1}.$$
Based on this Laurent expansion, we can derive the following expression for $S_f^{-1}$:
$$-\frac{1}{S_f(z)}=\frac{2}{m_j^2-1}(z-z_j)^2+O(z-z_j)^3.$$
Then we can choose an analytic branch of $(-S_f)^{-\frac12}$ near $z_j$ such that
\begin{equation}\label{3.5}
t=\sqrt{-\frac{1}{S_f(z)}}=\sqrt{\frac{2}{m_j^2-1}}(z-z_j)+O(z-z_j)^2.
\end{equation}
By the inverse function theorem, there exist $\delta_{j}>0$ and $r_{j}>0$ such that $t(z)$ is analytic and one-to-one in $|z-z_j|<\delta_{j}$, and its image contains the disk $|t|<r_{j}$.
Hence its inverse $z=\psi_{j}(t)$ is analytic in $|t|<r_{j}$ and maps this disk into $|z-z_j|<\delta_{j}$ and satisfies
\begin{equation}\label{3.6}
\psi_{j}'(t)=\frac{1}{t'(\psi_{j}(t))}.
\end{equation}
From \eqref{3.5} it follows that
$$t'(z)=\sqrt{\frac{2}{m_j^2-1}}+O(z-z_j),$$
which together with \eqref{3.6} gives that
\begin{equation}\label{3.7}
\psi_{j}(0)=z_j,\quad\psi_{j}'(0)=\sqrt{\frac{m_j^2-1}{2}}.
\end{equation}
Furthermore, by the definition of $t(z)$, we have
\begin{equation}\label{3.8}
S_f(\psi_{j}(t))=-\frac{1}{t^2}
\end{equation}
for $0<|t|<r_{j}$.

\par Next let $z_1,\dots,z_{d_1+1}$ be any $d_1+1$ distinct poles of $S_f$. For each $j=1,\ldots,d_1+1$, there exists $r_j>0$ such that $\psi_{j}(t)$ is analytic in $|t|<r_j$. Choose $r_0>0$ sufficiently small such that
$$r_0\leq\min\{r_1,\ldots,r_{d_1+1}\}.$$
Then all  $\psi_{j}(t)$ are analytic in $|t|<r_0$. It follows from \eqref{1.1} and \eqref{3.8} that
\begin{equation}\label{3.9}
P\left(f(\psi_{j}(t)),-\frac{1}{t^2}\right)=0
\end{equation}
for each $j=1,\ldots,d_1+1$.
\par Since $d_1=\deg_f P\geq1$, for each fixed $0<|t|<r_0$, \eqref{3.9} yields that at least two of
$$f(\psi_{1}(t)),\dots,f(\psi_{{d_1+1}}(t))$$
are equal. Therefore, we conclude that
\begin{equation}\label{3.9.0}
\prod_{1\leq i<j\leq d_1+1}\left(f(\psi_{i}(t))-f(\psi_{j}(t))\right)\equiv0,
\end{equation}
for $0<|t|<r_0$.
\par Since all factors in \eqref{3.9.0} are meromorphic in $|t|<r_0$, the identity \eqref{3.9.0} extends from $0<|t|<r_0$ to the whole disk $|t|<r_0$ and at least one of them vanishes identically. Hence there exist two distinct poles $z_i$ and $z_j$ among $z_1,\dots,z_{d_1+1}$ such that
\begin{equation}\label{3.9.1}
f(\psi_i(t))\equiv f(\psi_j(t)),\quad |t|<r_0.
\end{equation}
\par Next we claim that $z_j-z_i$ is a nonzero period of $f$. Let
$$h(z)=\psi_j(\psi_i^{-1}(z)).$$
By \eqref{3.7}, we have $\psi_i(0)=z_i$ and $\psi_i'(0)\ne0$. It follows from the inverse function theorem that $\psi_i^{-1}(z)$ is analytic in a neighborhood of $z_i$. Since $\psi_i^{-1}(z_i)=0$, we have $|\psi_i^{-1}(z)|<r_0$ in a sufficiently small neighborhood of $z_i$. Hence $h$ is analytic in this neighborhood. Moreover, by \eqref{3.7}, we obtain
\begin{equation}\label{3.10}
h(z_i)=z_j,\quad h'(z_i)=\frac{\psi_j'(0)}{\psi_i'(0)}=\sqrt{\frac{m_j^2-1}{m_i^2-1}}.
\end{equation}
Substituting $t=\psi_i^{-1}(z)$ into \eqref{3.8} and \eqref{3.9.1}, we obtain
\begin{equation}\label{3.11}
S_f(h(z))=S_f(z),\quad f(h(z))=f(z),
\end{equation}
 in a neighborhood of $z_i$. Therefore, by \eqref{3.11}, we obtain
$$S_f=S_{f\circ h}=(S_f\circ h)(h')^2+S_h=S_f(h')^2+S_h,$$
which gives
\begin{equation}\label{3.12}
S_h=\left(1-(h')^2\right)S_f.
\end{equation}

By \eqref{3.10}, then $h'(z_i)\not=0$ and $S_h$ is analytic at $z_i$. From $z_i$ is a double pole of $S_f$ and \eqref{3.12}, it follows that $z_i$ is a zero of $1-(h')^2$ with multiplicity at least 2, which yields $(h'(z_i))^2=1$.
\par Since \eqref{3.10} gives $h'(z_i)>0$, then we have
$$h'(z_i)=1,\quad m_i=m_j$$
and
$$h'(z)-1=\frac{(h'(z))^2-1}{h'(z)+1},$$
which yields that $z_i$ is also a zero of $h'(z)-1$ with multiplicity at least 2.
\par Next, we will prove that $h'\equiv1$. Assume $h'\not\equiv1$, then we can express $h'$ as Taylor series expansion around $z_i$:
$$h'(z)=1+b(z-z_i)^k+O(z-z_i)^{k+1},$$
where $k \geq 2$ and $b\not=0$. Based on this Taylor expansion, we can derive the following expressions
\begin{equation}\label{3.12.1}
\begin{aligned}
h''(z)&=kb(z-z_i)^{k-1}+O((z-z_i)^k),\\
h'''(z)&=k(k-1)b(z-z_i)^{k-2}+O((z-z_i)^{k-1}),\\
\frac{1}{h'(z)}&=1+O(z-z_i)^k.
\end{aligned}
\end{equation}
It follows from \eqref{3.12.1} that
\begin{equation}\label{3.12.2}
S_h(z)=k(k-1)b(z-z_i)^{k-2}+O(z-z_i)^{k-1}.
\end{equation}
On the other hand, Lemma \ref{Ishizaki} gives
$$S_f(z)=\frac{1-m_i^2}{2}(z-z_i)^{-2}+O\left({z-z_i}\right)^{-1}.$$
Hence, based on the Laurent expansions of $h'$ and $S_f$, we have
\begin{equation}\label{3.12.3}
\left(1-(h')^2\right)S_f=(m_i^2-1)b(z-z_i)^{k-2}+O((z-z_i)^{k-1}).
\end{equation}
By \eqref{3.12} and comparing the coefficients of \eqref{3.12.2}-\eqref{3.12.3}, we obtain
$$k(k-1)=m_i^2-1.$$
It follows from $k\geq2$ that
$$(k-1)^2<k(k-1)+1=m_i^2<k^2,$$
which is a  contradiction to $m_i\in\mathbb{Z}$. Therefore $h'\equiv1$, which yields $h(z)=z+c_0$ where $c_0$ is constant. And \eqref{3.10} gives $c_0=z_j-z_i$. It follows from \eqref{3.11} that
$$f(z+z_j-z_i)=f(z)$$
holds in a neighborhood of $z_i$.
Since $f$ is a meromorphic function on $\mathbb{C}$, then
$$f(z+z_j-z_i)-f(z)\equiv0,$$
which proves $z_j-z_i$ is a nonzero period of $f$.
\par If $f$ is elliptic, then $f\in W$. Thus, it suffices to consider the case where $f$ is simply periodic.
\par Let $\omega$ be a fundamental period of $f$. Hence each half-open fundamental period strip
$$\left\{z\in\mathbb{C}: a\leq\operatorname{Re}\left(\frac{z}{\omega}\right)<a+1\right\},\quad a\in\mathbb{R},$$
 contains at most $d_1$ distinct poles of $S_f$. It follows from every pole of $S_f$ is a double pole that
$$n(r,S_f)\leq 2d_1\left(\frac{2r}{|\omega|}+2\right)=O(r).$$
Consequently,
$$N(r,S_f)=O(r).$$
\par By the first inequality in \eqref{3.3} and the above estimate, we conclude that
\begin{equation}\label{3.111}
T(r,f)=O(r),\qquad r\notin E.
\end{equation}
Applying Lemma \ref{Laine1.1.1} to \eqref{3.111} with $\alpha=2$, we obtain
$$T(r,f)=O(2r)=O(r)$$
for all sufficiently large $r$.
\par Next, we may assume without loss of generality that $\omega=2\pi i$.
Since
$$n(r,f)\log2 \leq\int_r^{2r}\frac{n(t,f)}{t}\,\dd t\leq N(2r,f)\leq T(2r,f),$$
it follows from $T(r,f)=O(r)$ that
\begin{equation}\label{3.18}
n(r,f)=O(r).
\end{equation}
Then we can claim that $f$ has only finitely many poles in the fundamental period strip
$$D=\{z\in\C:0\leq\operatorname{Im}z<2\pi\}.$$
Otherwise, by the periodicity of $f$, we would have
$$\lim_{r\to\infty}\frac{n(r,f)}{r}=+\infty,$$
which contradicts \eqref{3.18}.

Let $a_1,\ldots,a_s$ be all the distinct poles of $f$
in $D$ with multiplicities $k_1,\ldots,k_s$, respectively.
Set
$$Q(z)=\prod_{j=1}^{s}(e^z-e^{a_j})^{k_j},$$
where $Q\equiv1$ if $f$ is entire.
Hence, it follows that the function
$$G(z)=f(z)Q(z)$$
is an entire function of period $2\pi\ii$.
Moreover,
\begin{equation}\label{3.19}
T(r,G)\leq T(r,f)+T(r,Q)=O(r).
\end{equation}
By \eqref{3.19} and applying Lemma \ref{ZZ2023} to $G$, there exists a rational function $R$ such that
$$G(z)=R(e^z).$$
Consequently,
$$f(z)=\frac{R(e^z)}{Q(z)}\in W.$$
This completes the proof of Theorem~\ref{thm:main}.
\end{proof}

\end{document}